\documentclass[11pt,a4paper]{amsart}
\usepackage[utf8x]{inputenc} 
\usepackage{latexsym}
\usepackage{color,graphicx,shortvrb}
\usepackage{amsmath, amssymb}
\usepackage{amsfonts}
\usepackage[colorlinks, bookmarks=true]{hyperref}
\newtheorem{theorem}{Theorem}[section]

\newtheorem{proposition}[theorem]{Proposition}
\newtheorem{corollary}[theorem]{Corollary}

\theoremstyle{definition}

\newtheorem{remark}[theorem]{Remark}

\title{On Hyers--Ulam--Rassias stability of Fréchet's functional equation}
\author[J. M. Almira]{Jose María Almira}
\address{J. M. Almira, Depto. Ingenier\'{\i}a y Tecnolog\'{\i}a de Computadores, Universidad de Murcia, 30100 Murcia, SPAIN}
\email{jmalmira@um.es}

\begin{document}
\keywords{Functional equations, Polynomial maps, Difference operators}
\subjclass[2020]{39B05, 39B52, 39A70}
\begin{abstract}
We study the Hyers--Ulam--Rassias stability inequality
\[
|\Delta_{h_1}\cdots\Delta_{h_{n+1}} f(x)| \le \varepsilon\,(h_1\cdots h_{n+1})^p
\]
for real-valued functions $f$ defined on an interval $I\subseteq\mathbb{R}$,  and  for $0\leq p<\infty$. Concretely, we demonstrate the existence of four different regimes in terms of the parameter $p$: $p>1$, $p=1$, $p=0$, and $0<p<1$.
\end{abstract}
\maketitle
\markboth{J. M. Almira}{Stability of Fréchet's functional equations}

\section{Introduction and Preliminaries}
The study of Hyers--Ulam--Rassias stability of functional equations, originating in the seminal works of Hyers~\cite{Hyers_1941} and Rassias~\cite{Rassias_1978} for the Cauchy equation, has been extensively developed for higher-order polynomial functional equations on semigroups, groups, and real intervals (see, e.g., \cite{Albert_Baker_1983, Daianu_2014a, Daianu_2014b, Daianu_2019, Kuczma_2009}). For Fr\'echet's functional equation $\Delta_{h_1}\cdots\Delta_{h_{n+1}} f(x) = 0$, a natural one-parameter family of stability inequalities is given by
\begin{equation}\label{eq:HUR_intro}
|\Delta_{h_1}\cdots\Delta_{h_{n+1}} f(x)| \le \varepsilon\,(h_1\cdots h_{n+1})^p
\qquad (0\le p<\infty).
\end{equation}
From the viewpoint of real analysis, $p=1$ is the critical scaling threshold: for a smooth function $f$, the mixed difference $\Delta_{h_1}\cdots\Delta_{h_{n+1}} f(x)$ behaves like $f^{(n+1)}(x)\,h_1\cdots h_{n+1}$ as $h_1,\dots,h_{n+1}\to 0^+$. Consequently, one expects $p>1$ to force exact solutions (superstability), $p=1$ to correspond to $C^n$-regularity with an $\varepsilon$-Lipschitz $n$-th derivative modulo polynomial maps, $p=0$ to recover classical Hyers--Ulam uniform stability, and $0<p<1$ to exhibit an intermediate behavior where none of the preceding three phenomena hold. The main contribution of this note is a complete classification of these four regimes on an interval $I\subseteq\mathbb{R}$, with particular emphasis on the critical case $p=1$, where we establish the exact equivalence (with the same constant $\varepsilon$) between the unmixed bound $\vert{}\Delta_h^{n+1} f(x)\vert{}\le\varepsilon h^{n+1}$ and the mixed bound~\eqref{eq:HUR_intro}, together with sharp Chebyshev and Taylor approximation estimates.

Given an integer $n\ge 0$, recall that $f:\mathbb{R}\to\mathbb{R}$ is a \emph{polynomial map} with functional degree $\operatorname{fdeg}(f)\le n$ if $\Delta_h^{n+1}f(x)=0$ for all $x,h\in\mathbb{R}$, where $\Delta_h = \tau_h - \operatorname{I}_d$, $\Delta_h^{k+1}f = \Delta_h(\Delta_h^{k}f)$ for $k=1,2,\dots$, and $(\tau_hf)(t) = f(t+h)$ for all $t,h\in\mathbb{R}$. Equivalently,
\[\Delta_{h_1}\Delta_{h_2}\cdots \Delta_{h_{n+1}}f(x)=0\]
for all $x,h_1,h_2,\dots,h_{n+1}\in\mathbb{R}$. Indeed, this is a direct corollary of the following result (see e.g.\ \cite[Theorem~2.14]{AlmiraHu_2027} for the details):

\begin{theorem}[Djokovi\'c]\label{lem:polar}
For every integer $m\ge 1$, there exist finitely many rational coefficients $c_\alpha\in\mathbb{Q}$ and multi-indices $u_\alpha\in\mathbb{Z}_{\ge 0}^m\setminus\{0\}$, $v_\alpha\in\mathbb{Z}_{\ge 0}^m$ ($\alpha=1,\dots,M$) such that, if $h=(h_1,\dots,h_m)\in\mathbb{R}^m$, then for each function $f:\mathbb{R}\to\mathbb{R}$,
\[\Delta_{h_1}\cdots\Delta_{h_m} f(x) = \sum_{\alpha=1}^M c_\alpha\,\Delta_{u_\alpha\cdot h}^m f(x + v_\alpha\cdot h),\]
where $w\cdot h = \sum_{j=1}^m w_{j} h_j$ denotes the scalar product of vectors in $\mathbb{R}^m$.
\end{theorem}

We denote by $\mathcal{P}_n(\mathbb{R})$ the vector space of polynomial maps of functional degree $\le n$, and by $\Pi_n$ the space of ordinary real polynomials of degree at most $n$. We also recall the following mixed-difference identity (see \cite[Lemma~11.4]{AlmiraHu_2027} for a proof): for any function $f:I\to\mathbb{R}$, any $h_1,\dots,h_{n+1}>0$, and any $x\in I\cap\bigl(I-\sum_{i=1}^{n+1} h_i\bigr)$,
\begin{equation}\label{eq:lemma23}
\Delta_{h_1}\Delta_{h_2}\cdots\Delta_{h_{n+1}} f(x)
= h_1 h_2\cdots h_{n+1} \sum_{\sigma\in S_{n+1}} [y_0^{(\sigma)}, y_1^{(\sigma)}, \dots, y_{n+1}^{(\sigma)}; f],
\end{equation}
where
\[[y_0^{(\sigma)}, y_1^{(\sigma)}, \dots, y_{n+1}^{(\sigma)};f]=\sum_{i=0}^{n+1} \frac{f(y_i^{(\sigma)})}{\prod_{j\ne i}(y_i^{(\sigma)}-y_j^{(\sigma)})}\]
is the $(n+1)$-st divided difference of $f$ at $y_0^{(\sigma)}, y_1^{(\sigma)}, \dots, y_{n+1}^{(\sigma)}$, $S_{n+1}$ is the symmetric group on $\{1,\dots,n+1\}$, $y_0^{(\sigma)} = x$, and $y_k^{(\sigma)} = x + \sum_{j=1}^k h_{\sigma(j)}$ for $k=1,\dots,n+1$.

A function $f: I \to \mathbb{R}$ is called \emph{$n$-convex} (or convex of order $n$) if all of its $(n+1)$-st divided differences are nonnegative:
\[[x_0, x_1, \dots, x_{n+1}; f] \ge 0 \quad \text{for all pairwise distinct } x_0, x_1, \dots, x_{n+1} \in I.\]
Under this convention, $0$-convex means nondecreasing and $1$-convex is ordinary convexity. Moreover, $f$ is called \emph{$n$-Wright convex} on $I$ if $\Delta_{h_1}\Delta_{h_2}\cdots\Delta_{h_{n+1}} f(x)\ge 0$ for all $x\in I$ and $h_1,\dots, h_{n+1}>0$ such that $[x,x+\sum_{k=1}^{n+1}h_k]\subseteq I$.
The following results are well known (see, e.g., \cite{AlmiraHu_2027, Hopf_1926, Popoviciu_1934, Popoviciu_1944, Ger, Maksa_Pales_2009, Pales_Shihab_2022, Kuczma_2009}):

\begin{theorem}[Hopf--Popoviciu {\cite{Hopf_1926, Popoviciu_1934, Popoviciu_1944}}]
Let $I \subseteq \mathbb{R}$ be an open interval and $n \ge 1$. A function $f: I \to \mathbb{R}$ is $n$-convex on $I$ if and only if $f$ is $(n-1)$-times differentiable on $I$ and $f^{(n-1)}$ is convex on $I$ (with the convention $f^{(0)} = f$ for $n=1$).
\end{theorem}

\begin{theorem}[Ger {\cite{AlmiraHu_2027, Ger}}]\label{teoGer}
Let $I\subseteq \mathbb{R}$ be an interval with nonempty interior. Assume that $\Delta_h^{n+1}f(x)=0$ for all $x,h\in\mathbb{R}$ such that $[x,x+(n+1)h]:=\{tx+(1-t)(x+(n+1)h):0\le t\le 1\}\subseteq I$. Then $f=P\vert{}_{I}$ for some polynomial map $P\in\mathcal{P}_n(\mathbb{R})$.
\end{theorem}

\begin{theorem}[Maksa and P\'{a}les {\cite{AlmiraHu_2027, Maksa_Pales_2009, Pales_Shihab_2022}}]\label{teo:Maksa_Pales}
Let $I\subseteq\mathbb{R}$ be an open interval and $n\ge 2$. A function $f:I\to\mathbb{R}$ is $n$-Wright convex if and only if $f(x)=g(x)+p(x)$ for all $x\in I$, where $g:I\to\mathbb{R}$ is continuous and $n$-convex, and $p$ is the restriction to $I$ of a polynomial map $P\in\mathcal{P}_n(\mathbb{R})$. Moreover, if we impose $P(\mathbb{Q})=\{0\}$, then $P$ is uniquely determined.
\end{theorem}

For $n=1$, the corresponding decomposition of a $1$-Wright convex (i.e., Wright-convex) function on an open interval $I$ into the sum of a continuous convex function and the restriction of an additive function (which lies in $\mathcal{P}_1(\mathbb{R})$) was established by Ng~\cite{Ng_1987}.

In particular, because every convex function on an open interval is continuous and admits nondecreasing left and right derivatives everywhere, an $n$-convex function on an open interval $I$ automatically satisfies $f \in C^{n-1}(I)$, and its one-sided $n$-th derivatives $f^{(n)}_-$ and $f^{(n)}_+$ exist everywhere on $I$, are nondecreasing, and coincide outside an at most countable set.

We also recall the classical regularity result that any polynomial map $P\in\mathcal{P}_n(\mathbb{R})$ which is bounded on a set of positive Lebesgue measure is necessarily an ordinary polynomial in $\Pi_n$ (see, e.g., \cite{AlmiraHu_2027, Kuczma_2009}).

In this note we use the results above to analyze the solutions $f:I\to\mathbb{R}$ of~\eqref{eq:HUR_intro} across the four regimes $p>1$, $p=1$, $p=0$, and $0<p<1$.

\section{The Supercritical Regime: $p>1$ (Superstability)}

\begin{theorem}\label{thm:super}
Let $I\subseteq\mathbb{R}$ be a nondegenerate interval, $n\ge 1$, $\varepsilon\ge 0$, $p>1$, and $f:I\to\mathbb{R}$. The following are equivalent:
\begin{enumerate}
\item $|\Delta_h^{n+1} f(x)|\le\varepsilon h^{(n+1)p}$ whenever $h>0$ and $[x,x+(n+1)h]\subseteq I$.
\item $|\Delta_{h_1}\cdots\Delta_{h_{n+1}} f(x)| \le \varepsilon\,(h_1\cdots h_{n+1})^p$ whenever $h_1,\dots,h_{n+1}>0$ and $[x, x+\sum_{i=1}^{n+1} h_i]\subseteq I$.
\item $\Delta_{h_1}\cdots\Delta_{h_{n+1}} f(x) = 0$ whenever $h_1,\dots,h_{n+1}>0$ and $[x, x+\sum_{i=1}^{n+1} h_i]\subseteq I$.
\item $\Delta_h^{n+1} f(x)=0$ whenever $h>0$ and $[x,x+(n+1)h]\subseteq I$.
\item There exists $P\in\mathcal{P}_n(\mathbb{R})$ such that $f = P|_I$.
\end{enumerate}
Moreover, if $f$ is additionally bounded on a subset of $I$ with positive Lebesgue measure, then $f$ is the restriction to $I$ of an ordinary polynomial of degree at most $n$.
\end{theorem}

\begin{proof}
The implication $(v)\Rightarrow (iv)$ follows from the definition of polynomial maps, and $(iii)\Rightarrow (ii)\Rightarrow (i)$ and $(iii)\Rightarrow (iv)$ are immediate. Assume now that $(iv)$ holds. If $h<0$ is such that $[x+(n+1)h,x]\subseteq I$, then writing $k=-h>0$ and iterating $\Delta_{-k}\phi(y)=-\Delta_k\phi(y-k)$ gives
\[
\Delta_h^{n+1}f(x) = (-1)^{n+1}\Delta_{-h}^{n+1}f(x+(n+1)h) = 0,
\]
since $[x+(n+1)h, x] = [x+(n+1)h, x+(n+1)h+(n+1)(-h)]\subseteq I$. Thus Theorem~\ref{teoGer} applies to $f$ and yields $(v)$. Moreover, $(v)$ implies $(iii)$ by Theorem~\ref{lem:polar}.

To prove $(ii)\Rightarrow (iii)$, fix $h_1,\dots,h_{n+1}>0$ and $x\in I\cap\bigl(I-\sum_{i=1}^{n+1} h_i\bigr)$, so that $[x, x+\sum_{i=1}^{n+1} h_i]\subseteq I$. For any integer $N\ge 1$, set $s_i := h_i/N > 0$. Using the telescoping operator identity
\[
\Delta_{h_i} = \tau_{s_i}^N - \operatorname{I}_d = \sum_{r_i=0}^{N-1} (\tau_{s_i}^{r_i+1}-\tau_{s_i}^{r_i}) = \sum_{r_i=0}^{N-1} \tau_{s_i}^{r_i}(\tau_{s_i}-\operatorname{I}_d) = \sum_{r_i=0}^{N-1} \tau_{r_i s_i}\Delta_{s_i},
\]
multiplying over $i=1,\dots,n+1$ gives
\begin{equation}\label{telescop}
\Delta_{h_1}\cdots\Delta_{h_{n+1}} f(x)
= \sum_{r_1=0}^{N-1}\cdots\sum_{r_{n+1}=0}^{N-1}
\Delta_{s_1}\cdots\Delta_{s_{n+1}} f\!\left(x + \sum_{i=1}^{n+1} r_i s_i\right).
\end{equation}
For every $(r_1,\dots,r_{n+1})\in\{0,\dots,N-1\}^{n+1}$ and every subset $A\subseteq\{1,\dots,n+1\}$,
\[
x \le x + \sum_{i=1}^{n+1} r_i s_i + \sum_{i\in A} s_i
\le x + \sum_{i=1}^{n+1} (r_i+1)s_i
\le x + \sum_{i=1}^{n+1} N s_i
= x + \sum_{i=1}^{n+1} h_i,
\]
so every evaluation point lies in $I$ and every summand satisfies~(ii). By the triangle inequality,
\begin{align*}
|\Delta_{h_1}\cdots\Delta_{h_{n+1}} f(x)|
&\le \sum_{r_1=0}^{N-1}\cdots\sum_{r_{n+1}=0}^{N-1} \varepsilon\,(s_1\cdots s_{n+1})^p \\
&= N^{n+1}\,\varepsilon\left(\frac{h_1\cdots h_{n+1}}{N^{n+1}}\right)^p
= \varepsilon\,(h_1\cdots h_{n+1})^p\, N^{(n+1)(1-p)}.
\end{align*}
Since $n+1\ge 2$ and $p>1$, we have $(n+1)(1-p)<0$. Letting $N\to\infty$ gives $\Delta_{h_1}\cdots\Delta_{h_{n+1}} f(x)=0$, which proves $(iii)$.

To prove $(i)\Rightarrow (iv)$, apply~\eqref{telescop} with $h_1=\cdots=h_{n+1}=h>0$:
\begin{equation}\label{telescop2}
\Delta_h^{n+1} f(x) = \sum_{r_1,\dots,r_{n+1}=0}^{N-1} \Delta_{h/N}^{n+1} f\bigl(x + (r_1+\cdots+r_{n+1})h/N\bigr).
\end{equation}
Hence $(i)$ yields
\[
|\Delta_h^{n+1} f(x)|
\le \sum_{r_1,\dots,r_{n+1}=0}^{N-1} \left|\Delta_{h/N}^{n+1} f\bigl(x + (r_1+\cdots+r_{n+1})h/N\bigr)\right|
\le \varepsilon\, h^{(n+1)p} N^{(n+1)(1-p)},
\]
which tends to $0$ as $N\to\infty$. Therefore $\Delta_h^{n+1} f(x)=0$ whenever $h>0$ and $[x,x+(n+1)h]\subseteq I$, proving $(iv)$.

Finally, if $f=P|_I$ (with $P\in\mathcal{P}_n(\mathbb{R})$) is bounded on a subset of $I$ with positive Lebesgue measure, then $P$ is bounded on that set and hence belongs to $\Pi_n$, so $f$ is the restriction to $I$ of an ordinary polynomial of degree at most $n$.
\end{proof}
\section{The Critical Regime: $p=1$ (Exact Equivalence and Sharp Stability)}

\begin{theorem}\label{thm:crit}
Let $I\subseteq\mathbb{R}$ be an open interval, $n\ge 1$, $\varepsilon\ge 0$, and $f:I\to\mathbb{R}$. The following four conditions are equivalent (with the exact same constant $\varepsilon$):
\begin{enumerate}
\item $|\Delta_h^{n+1} f(x)| \le \varepsilon\,h^{n+1}$ for all $h>0$ and $x\in I\cap(I-(n+1)h)$.
\item $|\Delta_{h_1}\cdots\Delta_{h_{n+1}} f(x)| \le \varepsilon\,h_1\cdots h_{n+1}$ for all $h_1,\dots,h_{n+1}>0$ and $x\in I\cap\bigl(I-\sum_{i=1}^{n+1} h_i\bigr)$.
\item
\[
\left|\sum_{\sigma\in S_{n+1}} [y_0^{(\sigma)}, y_1^{(\sigma)}, \dots, y_{n+1}^{(\sigma)}; f]\right| \le \varepsilon
\]
for all $h_1,\dots,h_{n+1}>0$ and $x\in I\cap\bigl(I-\sum_{i=1}^{n+1} h_i\bigr)$, where $y_0^{(\sigma)}=x$ and $y_k^{(\sigma)}=x+\sum_{j=1}^k h_{\sigma(j)}$, $k=1,\dots,n+1$.
\item There exist $P\in\mathcal{P}_n(\mathbb{R})$ and $g:I\to\mathbb{R}$ such that $f = g + P|_I$ and
\[
\bigl|[x_0, x_1, \dots, x_{n+1}; g]\bigr| \le \frac{\varepsilon}{(n+1)!}
\qquad \text{for all pairwise distinct } x_0,\dots,x_{n+1}\in I.
\]
Moreover, for any $g:I\to\mathbb{R}$, this divided-difference bound holds if and only if $g\in C^n(I)$ and $g^{(n)}$ is $\varepsilon$-Lipschitz on $I$ (i.e., $|g^{(n)}(y)-g^{(n)}(x)|\le\varepsilon|y-x|$ for all $x,y\in I$).
\end{enumerate}
\end{theorem}

\begin{proof}
We first establish the equivalence inside~(iv), then prove $(ii)\Leftrightarrow(iii)$, $(iv)\Rightarrow(ii)$, $(ii)\Rightarrow(iv)$, $(ii)\Rightarrow(i)$, and $(i)\Rightarrow(ii)$.

\medskip
\noindent\textbf{Equivalence inside~(iv).} Let $q(x) := \frac{x^{n+1}}{(n+1)!}$. Since $\deg(q)=n+1$ with leading coefficient $\frac{1}{(n+1)!}$, we have $[x_0,\dots,x_{n+1};q] = \frac{1}{(n+1)!}$ for all pairwise distinct $x_0,\dots,x_{n+1}\in\mathbb{R}$.

Suppose first that $|[x_0,\dots,x_{n+1};g]|\le\frac{\varepsilon}{(n+1)!}$ for all distinct $x_0,\dots,x_{n+1}\in I$. Then $h_\pm := \varepsilon q \pm g$ satisfy $[x_0,\dots,x_{n+1};h_\pm]\ge 0$, so $h_+$ and $h_-$ are $n$-convex on the open interval $I$. By the Hopf--Popoviciu theorem, the derivatives $\phi_\pm := h_\pm^{(n-1)}$ exist and are convex on $I$ (with $h_\pm^{(0)} = h_\pm$ for $n=1$). Since $\phi_+ + \phi_- = 2\varepsilon q^{(n-1)} = \varepsilon x^2$, taking left and right derivatives at any $x\in I$ yields
\[
\phi_{+,L}'(x) + \phi_{-,L}'(x) = 2\varepsilon x = \phi_{+,R}'(x) + \phi_{-,R}'(x).
\]
Convexity implies $\phi_{\pm,R}'(x) - \phi_{\pm,L}'(x)\ge 0$, and since these two nonnegative quantities sum to $0$, both vanish. Thus $h_\pm^{(n)} = \phi_\pm'$ exist everywhere on $I$ and are nondecreasing. By Darboux's theorem, a nondecreasing derivative on an interval has no jump discontinuities and is therefore continuous; hence $h_\pm\in C^n(I)$ and $g = \frac{1}{2}(h_+ - h_-)\in C^n(I)$. For any $x<y$ in $I$, the increments $h_+^{(n)}(y)-h_+^{(n)}(x)$ and $h_-^{(n)}(y)-h_-^{(n)}(x)$ are nonnegative and sum to $2\varepsilon(y-x)$, so
\[
\bigl|g^{(n)}(y)-g^{(n)}(x)\bigr|
= \frac{1}{2}\bigl|\bigl(h_+^{(n)}(y)-h_+^{(n)}(x)\bigr) - \bigl(h_-^{(n)}(y)-h_-^{(n)}(x)\bigr)\bigr|
\le \varepsilon(y-x).
\]

Conversely, suppose $g\in C^n(I)$ and $g^{(n)}$ is $\varepsilon$-Lipschitz on $I$. Fix pairwise distinct points $x_0,\dots,x_{n+1}\in I$, and set $a := \min_{0\le i\le n+1} x_i$ and $b := \max_{0\le i\le n+1} x_i$, so that $a<b$ and $[a,b]\subset I$. Since $I$ is open, choose $\eta_0>0$ such that $[a-2\eta_0,b+2\eta_0]\subset I$. Fix a mollifier $\varphi\in C_c^\infty((-1,1))$ with $\varphi\ge 0$ and $\int_{-1}^1 \varphi(s)\,ds = 1$, and for each $\eta\in(0,\eta_0)$ set $\varphi_\eta(s) := \eta^{-1}\varphi(s/\eta)$ and
\[
g_\eta(x) := \int_{-\eta}^{\eta} g(x-s)\,\varphi_\eta(s)\,ds
\qquad \bigl(x\in(a-\eta_0,b+\eta_0)\bigr).
\]
For $x\in(a-\eta_0,b+\eta_0)$ and $s\in[-\eta,\eta]$, we have $x-s\in[a-2\eta_0,b+2\eta_0]\subset I$. Substituting $t=x-s$ gives $g_\eta(x) = \int_{a-2\eta_0}^{b+2\eta_0} g(t)\,\varphi_\eta(x-t)\,dt$ (as $\operatorname{supp}(\varphi_\eta)\subset(-\eta,\eta)$), so $g_\eta\in C^\infty((a-\eta_0,b+\eta_0))$. Moreover, since $g\in C^n(I)$, differentiating under the integral sign $n$ times yields
\[
g_\eta^{(n)}(x) = \int_{-\eta}^{\eta} g^{(n)}(x-s)\,\varphi_\eta(s)\,ds
\qquad \bigl(x\in(a-\eta_0,b+\eta_0)\bigr).
\]
For any $x\in[a,b]$ and any $h\in\mathbb{R}$ with $0<|h|<\eta_0$, we have $x+h\in(a-\eta_0,b+\eta_0)$, so
\[
|g_\eta^{(n)}(x+h) - g_\eta^{(n)}(x)|
\le \int_{-\eta}^{\eta} |g^{(n)}(x+h-s) - g^{(n)}(x-s)|\,\varphi_\eta(s)\,ds
\le \varepsilon|h|.
\]
Dividing by $|h|$ and letting $h\to 0$ gives $|g_\eta^{(n+1)}(x)|\le\varepsilon$ on $[a,b]$. By the mean value theorem for divided differences (applying Rolle's theorem $n+1$ times to $g_\eta - P_{n+1}$, where $P_{n+1}\in\Pi_{n+1}$ interpolates $g_\eta$ at $x_0,\dots,x_{n+1}$ and has leading coefficient $[x_0,\dots,x_{n+1};g_\eta]$), there exists $\xi_\eta\in(a,b)$ such that
\[
\bigl|[x_0,\dots,x_{n+1}; g_\eta]\bigr| = \frac{|g_\eta^{(n+1)}(\xi_\eta)|}{(n+1)!} \le \frac{\varepsilon}{(n+1)!}.
\]
For each $i\in\{0,\dots,n+1\}$, continuity of $g$ at $x_i$ gives
\[
|g_\eta(x_i) - g(x_i)|
\le \int_{-\eta}^{\eta} |g(x_i-s) - g(x_i)|\,\varphi_\eta(s)\,ds
\le \sup_{|s|\le\eta} |g(x_i-s) - g(x_i)|
\xrightarrow{\eta\to 0^+} 0.
\]
Since $[x_0,\dots,x_{n+1}; g_\eta] = \sum_{i=0}^{n+1} \frac{g_\eta(x_i)}{\prod_{j\neq i}(x_i-x_j)}$, letting $\eta\to 0^+$ yields $\bigl|[x_0,\dots,x_{n+1}; g]\bigr|\le\frac{\varepsilon}{(n+1)!}$.

\medskip
\noindent\textbf{$(ii)\Leftrightarrow(iii)$.} Immediate from~\eqref{eq:lemma23}, since $h_1\cdots h_{n+1}>0$.

\medskip
\noindent\textbf{$(iv)\Rightarrow(ii)$.} We know that $\Delta_{h_1}\cdots\Delta_{h_{n+1}} P = 0$. Applying~\eqref{eq:lemma23} to $g$,
\begin{align*}
|\Delta_{h_1}\cdots\Delta_{h_{n+1}} f(x)|
&= |\Delta_{h_1}\cdots\Delta_{h_{n+1}} g(x)|
\le h_1\cdots h_{n+1} \sum_{\sigma\in S_{n+1}} \bigl|[y_0^{(\sigma)},\dots,y_{n+1}^{(\sigma)}; g]\bigr|\\
&\le h_1\cdots h_{n+1}\cdot(n+1)!\,\frac{\varepsilon}{(n+1)!}
= \varepsilon\,h_1\cdots h_{n+1}.
\end{align*}

\medskip
\noindent\textbf{$(ii)\Rightarrow(iv)$.} If $I=\emptyset$, the claim holds vacuously; assume therefore that $I$ is nonempty. For $q(x) = \frac{x^{n+1}}{(n+1)!}$, identity~\eqref{eq:lemma23} gives $\Delta_{h_1}\cdots\Delta_{h_{n+1}} q(x) = h_1\cdots h_{n+1}$. Therefore, (ii)~implies that both $f_+ := \varepsilon q + f$ and $f_- := \varepsilon q - f$ are $n$-Wright convex on $I$. By Theorem~\ref{teo:Maksa_Pales} (for $n\ge 2$) and Ng's decomposition theorem~\cite{Ng_1987} (for $n=1$), there exist continuous $n$-convex functions $g_\pm:I\to\mathbb{R}$ and polynomial maps $P_\pm\in\mathcal{P}_n(\mathbb{R})$ such that $f_\pm = g_\pm + P_\pm|_I$.

Adding these decompositions yields $2\varepsilon q = (g_+ + g_-) + (P_+ + P_-)|_I$. Set $Q_0 := P_+ + P_- \in \mathcal{P}_n(\mathbb{R})$. Since $Q_0|_I = 2\varepsilon q - (g_+ + g_-)$ is continuous on the nonempty open interval $I$, the polynomial map $Q_0$ is bounded on any nondegenerate compact subinterval $[a,b]\subset I$, which has positive Lebesgue measure. Consequently, $Q_0\in\Pi_n$~\cite{Kuczma_2009}. Therefore $[x_0,\dots,x_{n+1}; Q_0] = 0$ for all pairwise distinct $x_0,\dots,x_{n+1}\in I$, so
\[
[x_0,\dots,x_{n+1}; g_+] + [x_0,\dots,x_{n+1}; g_-]
= 2\varepsilon[x_0,\dots,x_{n+1}; q] - [x_0,\dots,x_{n+1}; Q_0]
= \frac{2\varepsilon}{(n+1)!}.
\]
Set $g := \frac{1}{2}(g_+ - g_-)$ and $P := \frac{1}{2}(P_+ - P_-)\in\mathcal{P}_n(\mathbb{R})$. Then $f = g + P|_I$. Because $g_+$ and $g_-$ are $n$-convex on $I$, both divided differences $[x_0,\dots,x_{n+1}; g_+]$ and $[x_0,\dots,x_{n+1}; g_-]$ are nonnegative, whence
\begin{align*}
\bigl|[x_0,\dots,x_{n+1}; g]\bigr|
&= \frac{1}{2}\bigl|[x_0,\dots,x_{n+1}; g_+] - [x_0,\dots,x_{n+1}; g_-]\bigr| \\
&\le \frac{1}{2}\bigl([x_0,\dots,x_{n+1}; g_+] + [x_0,\dots,x_{n+1}; g_-]\bigr)
= \frac{\varepsilon}{(n+1)!}.
\end{align*}

\medskip
\noindent\textbf{$(ii)\Rightarrow(i)$.} Specialize~(ii) to $h_1=\cdots=h_{n+1}=h$.

\medskip
\noindent\textbf{$(i)\Rightarrow(ii)$.} Set $m=n+1$ and let $(c_\alpha, u_\alpha, v_\alpha)_{\alpha=1}^M$ be the data supplied by Theorem~\ref{lem:polar}. Define
\[
B := \max_{1\le\alpha\le M}\max_{1\le j\le m} (v_{\alpha,j} + m u_{\alpha,j}),
\qquad
C_m := \sum_{\alpha=1}^M |c_\alpha|\left(\sum_{j=1}^m u_{\alpha,j}\right)^m.
\]

\emph{Step 1 (Qualitative bound with constant $C_m\varepsilon$).} Fix $x\in I$ and $h_1,\dots,h_m>0$ such that $[x,x+\sum_{j=1}^m h_j]\subset I$. Because $I$ is open, there exists $\eta>0$ such that $[x,x+\sum_{j=1}^m h_j + \eta]\subset I$. For integers $N > \max_j (1/h_j)$, put
\[
k_j := \lfloor N h_j\rfloor\in\mathbb{Z}_{>0}, \qquad s_j := \frac{h_j}{k_j} > 0 \qquad (j=1,\dots,m).
\]
Note that $N s_j = \frac{N h_j}{\lfloor N h_j\rfloor}\to 1$ as $N\to\infty$ (in particular, $s_j\to 0$). Choose $N$ large enough that $B\sum_{j=1}^m s_j \le \eta$. Telescoping along $h_j = k_j s_j$ gives
\[
\Delta_{h_1}\cdots\Delta_{h_m} f(x)
= \sum_{r_1=0}^{k_1-1}\cdots\sum_{r_m=0}^{k_m-1} \Delta_{s_1}\cdots\Delta_{s_m} f(y_r),
\qquad y_r := x + \sum_{j=1}^m r_j s_j.
\]
Extending $f$ by $0$ outside $I$ and applying Theorem~\ref{lem:polar} with the commuting operators $\tau_{s_1},\dots,\tau_{s_m}$ gives
\[
\Delta_{s_1}\cdots\Delta_{s_m} f(y_r)
= \sum_{\alpha=1}^M c_\alpha\,\Delta_{u_\alpha\cdot s}^m f(y_r + v_\alpha\cdot s),
\]
where $u_\alpha\cdot s = \sum_{j=1}^m u_{\alpha,j} s_j > 0$. Every point evaluated on either side has the form $y_r + v_\alpha\cdot s + t(u_\alpha\cdot s)$ ($0\le t\le m$) or $y_r + \sum_{j\in A} s_j$ ($A\subseteq\{1,\dots,m\}$), all of which satisfy
\[
x \le y_r \le \text{point} \le x + \sum_{j=1}^m (k_j-1)s_j + B\sum_{j=1}^m s_j \le x + \sum_{j=1}^m h_j + \eta,
\]
and therefore lie inside $I$. Applying hypothesis~(i) to each summand yields
\begin{align*}
|\Delta_{h_1}\cdots\Delta_{h_m} f(x)|
&\le k_1\cdots k_m \sum_{\alpha=1}^M |c_\alpha|\,\varepsilon\,(u_\alpha\cdot s)^m \\
&= \varepsilon\,(k_1 s_1)\cdots(k_m s_m) \sum_{\alpha=1}^M |c_\alpha|\,\frac{(u_\alpha\cdot s)^m}{s_1\cdots s_m}
= \varepsilon\,h_1\cdots h_m \sum_{\alpha=1}^M |c_\alpha|\,\frac{\bigl(\sum_{j=1}^m u_{\alpha,j}(N s_j)\bigr)^m}{\prod_{j=1}^m (N s_j)}.
\end{align*}
Letting $N\to\infty$ (since $N s_j\to 1$ for every $j$) yields $|\Delta_{h_1}\cdots\Delta_{h_m} f(x)| \le C_m\varepsilon\,h_1\cdots h_m$.

\emph{Step 2 (Sharpening from $C_m\varepsilon$ to $\varepsilon$).} Applying the already established implication $(ii)\Rightarrow(iv)$ with constant $C_m\varepsilon$ gives $f = g + P|_I$ with $P\in\mathcal{P}_n(\mathbb{R})$, $g\in C^n(I)$, and $g^{(n)}$ $(C_m\varepsilon)$-Lipschitz on $I$. In particular, $g^{(n)}$ is locally absolutely continuous on $I$, its derivative $g^{(n+1)}$ exists almost everywhere and belongs to $L^\infty(I)$, and $g^{(n)}(y) - g^{(n)}(x) = \int_x^y g^{(n+1)}(t)\,dt$.

Because $\Delta_h^{n+1} P = 0$, hypothesis~(i) gives $|\Delta_h^{n+1} g(x)|\le\varepsilon h^{n+1}$ for all $h>0$ and $x\in I\cap(I-(n+1)h)$. By iterating the fundamental theorem of calculus $n+1$ times (using Fubini's theorem and the boundedness of $g^{(n+1)}$),
\[
\Delta_h^{n+1} g(x) = \int_{[0,h]^{n+1}} g^{(n+1)}(x + t_1 + \cdots + t_{n+1})\,dt_1\cdots dt_{n+1}.
\]
Let $x\in I$ be any Lebesgue point of $g^{(n+1)}$. For $h>0$ small enough that $[x,x+(n+1)h]\subset I$, substituting $s = t_1 + \cdots + t_{n+1}$ in the innermost integral $dt_{n+1}$ gives
\begin{align*}
\left|\frac{\Delta_h^{n+1} g(x)}{h^{n+1}} - g^{(n+1)}(x)\right|
&\le \frac{1}{h^n}\int_{[0,h]^n}\left(\frac{1}{h}\int_{t_1+\cdots+t_n}^{t_1+\cdots+t_n+h} |g^{(n+1)}(x+s)-g^{(n+1)}(x)|\,ds\right)dt_1\cdots dt_n \\
&\le \frac{1}{h}\int_0^{(n+1)h} |g^{(n+1)}(x+s)-g^{(n+1)}(x)|\,ds \\
&= (n+1)\cdot\frac{1}{(n+1)h}\int_x^{x+(n+1)h} |g^{(n+1)}(y)-g^{(n+1)}(x)|\,dy \xrightarrow{h\to 0^+} 0.
\end{align*}
Hence $|g^{(n+1)}(x)| = \lim_{h\to 0^+} h^{-(n+1)}|\Delta_h^{n+1} g(x)|\le\varepsilon$ at every Lebesgue point, i.e., $\|g^{(n+1)}\|_{L^\infty(I)}\le\varepsilon$. Therefore, for all $x<y$ in $I$,
\[
|g^{(n)}(y) - g^{(n)}(x)| = \left|\int_x^y g^{(n+1)}(t)\,dt\right| \le \varepsilon(y-x).
\]
Thus $g^{(n)}$ is $\varepsilon$-Lipschitz on $I$, establishing~(iv) with the exact constant $\varepsilon$, and $(iv)\Rightarrow(ii)$ concludes the proof.
\end{proof}

\begin{corollary}
Assume $I\subseteq\mathbb{R}$ is an open interval and $f:I\to\mathbb{R}$ satisfies any of conditions~(i)--(iv) of Theorem~\ref{thm:crit}.
\begin{enumerate}
\item If $I=(a,b)$ is bounded, there exists $\widetilde{P}\in\mathcal{P}_n(\mathbb{R})$ such that
\[
\sup_{x\in(a,b)} |f(x) - \widetilde{P}(x)| \le \frac{\varepsilon}{(n+1)!\,2^{2n+1}}\,(b-a)^{n+1},
\]
and the constant $\frac{1}{(n+1)!\,2^{2n+1}}$ is sharp.
\item For any basepoint $x_0\in I$, there exists $\widetilde{P}\in\mathcal{P}_n(\mathbb{R})$ such that
\[
|f(x) - \widetilde{P}(x)| \le \frac{\varepsilon}{(n+1)!}\,|x-x_0|^{n+1}
\qquad \text{for all } x\in I,
\]
and the constant $\frac{1}{(n+1)!}$ is sharp.
\end{enumerate}
\end{corollary}

\begin{proof}
Write $f = g + P|_I$ as in Theorem~\ref{thm:crit}(iv), so $g\in C^n(I)$, $g^{(n)}$ is $\varepsilon$-Lipschitz, and $\|g^{(n+1)}\|_{L^\infty(I)}\le\varepsilon$.

For~(i), since $g^{(n)}$ is uniformly continuous (hence bounded) on $(a,b)$, successively $g^{(n-1)},\dots,g$ are Lipschitz on $(a,b)$, so $g$ extends continuously to $[a,b]$. Let $Q_n\in\Pi_n$ interpolate $g$ at the $n+1$ Chebyshev nodes
\[
t_j = \frac{a+b}{2} + \frac{b-a}{2}\cos\!\left(\frac{(2j+1)\pi}{2(n+1)}\right)\in(a,b)
\qquad (j=0,\dots,n).
\]
Setting $\widetilde{P} := P + Q_n\in\mathcal{P}_n(\mathbb{R})$, the Newton remainder identity gives, for all $x\in(a,b)\setminus\{t_0,\dots,t_n\}$,
\begin{align*}
|f(x)-\widetilde{P}(x)|
&= |g(x)-Q_n(x)|
= \bigl|[t_0,\dots,t_n,x;g]\bigr|\prod_{j=0}^n |x-t_j| \\
&\le \frac{\varepsilon}{(n+1)!}\left(\frac{b-a}{2}\right)^{n+1}\frac{1}{2^n}
= \frac{\varepsilon}{(n+1)!\,2^{2n+1}}(b-a)^{n+1},
\end{align*}
since $\prod_{j=0}^n (x-t_j) = \bigl(\frac{b-a}{2}\bigr)^{n+1} 2^{-n} T_{n+1}\!\bigl(\frac{2x-(a+b)}{b-a}\bigr)$, where $T_{n+1}$ denotes the Chebyshev polynomial of the first kind of degree $n+1$, and $\sup_{u\in[-1,1]} |T_{n+1}(u)| = 1$. (At $x=t_j$, the error is $0$.) Sharpness is attained by $f(x) = \frac{\varepsilon}{(n+1)!} x^{n+1}$: any $\widetilde{P}\in\mathcal{P}_n(\mathbb{R})$ with $f-\widetilde{P}$ bounded on $(a,b)$ is itself bounded on $(a,b)$ and hence belongs to $\Pi_n$; by Chebyshev's equioscillation theorem, $\inf_{Q\in\Pi_n} \sup_{x\in(a,b)} |x^{n+1}-Q(x)| = \frac{(b-a)^{n+1}}{2^{2n+1}}$.

For~(ii), let $P_{\mathrm{Tay}}(x) = \sum_{k=0}^n \frac{g^{(k)}(x_0)}{k!}(x-x_0)^k\in\Pi_n$ be the $n$-th Taylor polynomial of $g$ at $x_0$, and set $\widetilde{P} := P + P_{\mathrm{Tay}}\in\mathcal{P}_n(\mathbb{R})$. By Taylor's formula with integral remainder (valid since $g\in C^n(I)$ and $g^{(n)}$ is locally absolutely continuous),
\[
|f(x)-\widetilde{P}(x)|
= |g(x)-P_{\mathrm{Tay}}(x)|
= \left|\frac{1}{n!}\int_{x_0}^x (x-t)^n g^{(n+1)}(t)\,dt\right|
\le \frac{\varepsilon}{n!}\left|\int_{x_0}^x |x-t|^n\,dt\right|
= \frac{\varepsilon}{(n+1)!}|x-x_0|^{n+1}.
\]
Sharpness is attained by $f(x) = \frac{\varepsilon}{(n+1)!}(x-x_0)^{n+1}$: if $\widetilde{P}\in\mathcal{P}_n(\mathbb{R})$ satisfies $|f(x)-\widetilde{P}(x)|\le C|x-x_0|^{n+1}$ on $I$, then $\widetilde{P}$ is bounded near $x_0$ and hence belongs to $\Pi_n$; letting $x\to x_0$ forces $\widetilde{P}^{(k)}(x_0)=0$ for $0\le k\le n$, so $\widetilde{P}\equiv 0$ and therefore $C\ge\frac{\varepsilon}{(n+1)!}$.
\end{proof}

\section{The Classical Hyers--Ulam Regime: $p=0$}

For completeness, we record the $p=0$ counterpart of our framework. Via the mixed-difference identity~\eqref{eq:lemma23}, the classical stability theorems of Hyers~\cite{Hyers_1941}, Albert and Baker~\cite{Albert_Baker_1983}, and Whitney~\cite{Whitney_1957} translate directly into a weighted symmetrized divided-difference characterization.

\begin{theorem}\label{thm:zero}
Let $I\subseteq\mathbb{R}$ be an interval, $n\ge 1$, $\varepsilon\ge 0$, and $f:I\to\mathbb{R}$.
\begin{enumerate}
\item The mixed bound $|\Delta_{h_1}\cdots\Delta_{h_{n+1}} f(x)|\le\varepsilon$ for all $h_1,\dots,h_{n+1}>0$ and $x\in I\cap\bigl(I-\sum_{i=1}^{n+1} h_i\bigr)$ is equivalent to the weighted symmetrized divided-difference inequality
\begin{equation}\label{eq:star}
\left|\sum_{\sigma\in S_{n+1}} [y_0^{(\sigma)}, \dots, y_{n+1}^{(\sigma)}; f]\right|
\le \frac{\varepsilon}{h_1\cdots h_{n+1}}
\qquad \text{whenever } h_1,\dots,h_{n+1}>0,\; \Bigl[x, x+\sum_{i=1}^{n+1} h_i\Bigr]\subseteq I.
\end{equation}
\item There exists a constant $K_{n+1}>0$ depending only on $n$ such that if $f:\mathbb{R}\to\mathbb{R}$ satisfies~\eqref{eq:star}, then there exists $P\in\mathcal{P}_n(\mathbb{R})$ with
\[
\sup_{x\in\mathbb{R}} |f(x) - P(x)| \le K_{n+1}\,\varepsilon.
\]
(For $n=1$, one may take $K_2=1$.)
\item If $f\in C([a,b])$ satisfies~\eqref{eq:star}, then there exists an ordinary polynomial $P\in\Pi_n$ such that
\[
\sup_{x\in[a,b]} |f(x) - P(x)| \le W(n+1)\,\varepsilon,
\]
where $W(n+1)$ is the Whitney constant of order $n+1$ (independent of $a,b$; in particular, $W(2)=\frac{1}{2}$~\cite{Whitney_1957} and $W(n+1)\le 2+e^{-2}$ for all $n\ge 1$~\cite{GKS_2002}).
\item Conversely, if $\sup_{x\in I} |f(x)-P(x)|\le\delta$ for some $P\in\mathcal{P}_n(\mathbb{R})$, then~\eqref{eq:star} holds with $\varepsilon = 2^{n+1}\delta$.
\end{enumerate}
\end{theorem}

\begin{proof}
Part~(i) is immediate from~\eqref{eq:lemma23} upon dividing by $h_1\cdots h_{n+1}>0$.

For~(ii), part~(i) yields $|\Delta_{h_1}\cdots\Delta_{h_{n+1}} f(x)|\le\varepsilon$ for all $x\in\mathbb{R}$ and $h_1,\dots,h_{n+1}>0$. Taking $h_1=\cdots=h_{n+1}=h>0$ gives $|\Delta_h^{n+1} f(x)|\le\varepsilon$ for all $x\in\mathbb{R}$ and $h>0$. This extends to all $h\in\mathbb{R}$: for $h=0$ it is trivial, and for $h<0$, writing $k=-h>0$ and iterating $\Delta_{-k}\phi(y) = -\Delta_k\phi(y-k)$ gives
\[
|\Delta_h^{n+1} f(x)| = |(-1)^{n+1}\Delta_k^{n+1} f(x-(n+1)k)| \le \varepsilon.
\]
By the Albert--Baker stability theorem~\cite{Albert_Baker_1983} for bounded $(n+1)$-st differences on $\mathbb{R}$, there exist a constant $K_{n+1}>0$ (depending only on $n$) and a polynomial map $P\in\mathcal{P}_n(\mathbb{R})$ such that $\sup_{x\in\mathbb{R}} |f(x)-P(x)|\le K_{n+1}\varepsilon$. By Theorem~\ref{lem:polar} and~\eqref{eq:lemma23}, $\sum_{\sigma\in S_{n+1}} [y_0^{(\sigma)},\dots,y_{n+1}^{(\sigma)};P] = 0$ identically. (For $n=1$, setting $F(x):=f(x)-f(0)$ gives $|F(x+y)-F(x)-F(y)| = |\Delta_x\Delta_y f(0)|\le\varepsilon$ for all $x,y\in\mathbb{R}$ by shifting negative steps; the standard Hyers sequence $a(x):=\lim_{k\to\infty} 2^{-k}F(2^k x)$~\cite{Hyers_1941} yields an additive function with $|f(x)-(a(x)+f(0))|\le\varepsilon$, giving $K_2=1$.)

For~(iii), part~(i) with $h_1=\cdots=h_{n+1}=h>0$ gives $|\Delta_h^{n+1} f(x)|\le\varepsilon$ for all $h>0$ and $x\in[a,b-(n+1)h]$, so the $(n+1)$-st modulus of smoothness satisfies $\omega_{n+1}\bigl(\frac{b-a}{n+1};f;[a,b]\bigr)\le\varepsilon$. Whitney's theorem~\cite{Whitney_1957} then furnishes $P\in\Pi_n$ such that $\sup_{x\in[a,b]} |f(x)-P(x)|\le W(n+1)\varepsilon$.

For~(iv), if $\sup_{x\in I} |f(x)-P(x)|\le\delta$ for $P\in\mathcal{P}_n(\mathbb{R})$, then by Theorem~\ref{lem:polar} and the binomial expansion of $\Delta_{h_1}\cdots\Delta_{h_{n+1}}$,
\[
|\Delta_{h_1}\cdots\Delta_{h_{n+1}} f(x)|
= |\Delta_{h_1}\cdots\Delta_{h_{n+1}}(f-P)(x)|
\le \sum_{A\subseteq\{1,\dots,n+1\}} \left|(f-P)\!\left(x+\sum_{i\in A} h_i\right)\right|
\le 2^{n+1}\delta,
\]
and~\eqref{eq:lemma23} translates this directly into~\eqref{eq:star} with $\varepsilon = 2^{n+1}\delta$.
\end{proof}

\section{The Intermediate Regime: $0<p<1$}

For every $p\in(0,1)$, neither the superstability of $p>1$, the $C^n$-Lipschitz regularity of $p=1$, nor the uniform bounded-distance stability of $p=0$ holds.

\begin{proposition}
Let $n\ge 1$ and $p\in(0,1)$, and set $s := (n+1)p \in (0,n+1)$. Define $f:\mathbb{R}\to\mathbb{R}$ by
\[
f(x) := x_+^s = \begin{cases} x^s & \text{if } x>0,\\ 0 & \text{if } x\le 0. \end{cases}
\]
Write $s = k + \alpha$ with $k := \lfloor s \rfloor \in \{0,1,\dots,n\}$ and $\alpha := s - k \in [0,1)$, and set $c_s := \prod_{j=0}^{k-1}(s-j)$ (with the empty product $c_s := 1$ when $k=0$). Then:
\begin{enumerate}
\item $|\Delta_{h_1}\cdots\Delta_{h_{n+1}} f(x)| \le 2^{n-k} c_s\,(h_1\cdots h_{n+1})^p$ for all $x\in\mathbb{R}$ and all $h_1,\dots,h_{n+1}>0$. (Rescaling $f$ yields the same inequality for any prescribed $\varepsilon>0$.)
\item $f\notin\mathcal{P}_n(\mathbb{R})$, so Theorem~\ref{thm:super} fails.
\item $f$ admits no decomposition $f = g + P$ with $P\in\mathcal{P}_n(\mathbb{R})$, $g\in C^n(\mathbb{R})$, and $g^{(n)}$ Lipschitz on $\mathbb{R}$, so Theorem~\ref{thm:crit}(iv) fails.
\item $\sup_{x\in\mathbb{R}} |f(x) - P(x)| = \infty$ for every $P\in\mathcal{P}_n(\mathbb{R})$, so Theorem~\ref{thm:zero}(ii) fails.
\end{enumerate}
\end{proposition}

\begin{proof}
For~(i), because the difference operators $\Delta_{h_1},\dots,\Delta_{h_{n+1}}$ commute and $(h_1\cdots h_{n+1})^p$ is symmetric in $h_1,\dots,h_{n+1}$, we may assume without loss of generality that $0 < h_1 \le h_2 \le \cdots \le h_{n+1}$. We first show that for every $y\in\mathbb{R}$,
\begin{equation}\label{eq:interm_step}
|\Delta_{h_1}\cdots\Delta_{h_{k+1}} f(y)| \le c_s\, h_1\cdots h_k h_{k+1}^\alpha
\end{equation}
(where the empty product $h_1\cdots h_k$ equals $1$ when $k=0$). We distinguish three cases:
\begin{itemize}
\item If $k=0$, then $0<\alpha=s<1$. Since $u\mapsto u_+$ is $1$-Lipschitz and $a^\alpha - b^\alpha \le (a-b)^\alpha$ for all $a\ge b\ge 0$, we have $|\Delta_{h_1} f(y)| = |(y+h_1)_+^\alpha - y_+^\alpha| \le h_1^\alpha$, which is~\eqref{eq:interm_step}.
\item If $k\ge 1$ and $\alpha\in(0,1)$, then $f\in C^k(\mathbb{R})$ with $f^{(k)}(u) = c_s\, u_+^\alpha$, which is globally $\alpha$-H\"older continuous with constant $c_s$. Iterating the fundamental theorem of calculus $k$ times and applying $\Delta_{h_{k+1}}$ gives
\[
\Delta_{h_1}\cdots\Delta_{h_{k+1}} f(y)
= \int_{[0,h_1]\times\cdots\times[0,h_k]} \bigl(f^{(k)}(y+h_{k+1}+t_1+\cdots+t_k) - f^{(k)}(y+t_1+\cdots+t_k)\bigr)\,dt_1\cdots dt_k,
\]
and bounding the integrand by $c_s h_{k+1}^\alpha$ yields~\eqref{eq:interm_step}.
\item If $k\ge 1$ and $\alpha=0$, then $s=k\in\{1,\dots,n\}$, $f\in C^{k-1}(\mathbb{R})$, $f^{(k-1)}(u) = k!\,u_+$ is locally absolutely continuous, and $f^{(k)}(u) = k!\,\mathbf{1}_{(0,\infty)}(u)$ almost everywhere. Iterating the fundamental theorem of calculus $k$ times yields
\[
0 \le \Delta_{h_1}\cdots\Delta_{h_k} f(y)
= k!\int_{[0,h_1]\times\cdots\times[0,h_k]} \mathbf{1}_{(0,\infty)}(y+t_1+\cdots+t_k)\,dt_1\cdots dt_k
\le k!\, h_1\cdots h_k
\]
for all $y\in\mathbb{R}$. Taking $\Delta_{h_{k+1}}$ gives $|\Delta_{h_1}\cdots\Delta_{h_{k+1}} f(y)| \le k!\, h_1\cdots h_k = c_s\, h_1\cdots h_k h_{k+1}^0$, again establishing~\eqref{eq:interm_step}.
\end{itemize}
Applying the remaining $n-k$ difference operators $\Delta_{h_{k+2}},\dots,\Delta_{h_{n+1}}$ to~\eqref{eq:interm_step} via the triangle inequality ($|\Delta_h\phi|\le 2\|\phi\|_\infty$) yields
\[
|\Delta_{h_1}\cdots\Delta_{h_{n+1}} f(x)| \le 2^{n-k} c_s\, h_1\cdots h_k h_{k+1}^\alpha.
\]
Finally, since $h_j \le h_{k+1}$ for $1\le j\le k$ (with $1-p>0$) and $h_j \ge h_{k+1}$ for $k+2\le j\le n+1$ (with $-p<0$), we obtain
\[
\frac{h_1\cdots h_k h_{k+1}^\alpha}{(h_1\cdots h_{n+1})^p}
= \left(\prod_{j=1}^k h_j^{1-p}\right) h_{k+1}^{\alpha-p} \left(\prod_{j=k+2}^{n+1} h_j^{-p}\right)
\le h_{k+1}^{k(1-p) + (\alpha-p) - (n-k)p}
= h_{k+1}^{k+\alpha-(n+1)p}
= 1,
\]
which completes the proof of~(i).

For~(ii), if $f\in\mathcal{P}_n(\mathbb{R})$, then continuity of $f$ would force $f\in\Pi_n$; since $f=0$ on $(-\infty,0)$, this would imply $f\equiv 0$, a contradiction.

For~(iii), suppose $f = g + P$ with $P\in\mathcal{P}_n(\mathbb{R})$, $g\in C^n(\mathbb{R})$, and $g^{(n)}$ Lipschitz on $\mathbb{R}$. Then $P = f - g$ is continuous on $\mathbb{R}$ and hence belongs to $\Pi_n$. Therefore $f = g + P$ itself lies in $C^n(\mathbb{R})$ with $f^{(n)} = g^{(n)} + P^{(n)}$ Lipschitz on $\mathbb{R}$. However, if $s\le n$ (i.e., $p\le\frac{n}{n+1}$), then $f\notin C^n(\mathbb{R})$ at $0$; and if $n<s<n+1$ (i.e., $\frac{n}{n+1}<p<1$), then $f^{(n)}(x) = c_s\,x_+^{s-n}$ satisfies $x^{-1}(f^{(n)}(x)-f^{(n)}(0)) = c_s\,x^{s-n-1}\to\infty$ as $x\to 0^+$, so $f^{(n)}$ is not Lipschitz near $0$.

For~(iv), suppose $\sup_{x\in\mathbb{R}} |f(x)-P(x)|<\infty$ for some $P\in\mathcal{P}_n(\mathbb{R})$. Since $f=0$ on $(-\infty,0)$, the polynomial map $P$ is bounded on $(-\infty,0)$ (a set of positive Lebesgue measure) and hence belongs to $\Pi_n$. Every ordinary polynomial bounded on $(-\infty,0)$ is constant, which contradicts $f(x) = x^s\to\infty$ as $x\to\infty$.
\end{proof}

\begin{remark}
The intermediate regime $0<p<1$ raises two natural open problems. First, does the unmixed bound $|\Delta_h^{n+1} f(x)|\le\varepsilon h^{(n+1)p}$ still imply a mixed bound $|\Delta_{h_1}\cdots\Delta_{h_{n+1}} f(x)|\le C\varepsilon (h_1\cdots h_{n+1})^p$ on an open interval $I$, as in Theorem~\ref{thm:crit}? Second, does every solution of~\eqref{eq:HUR_intro} for $0<p<1$ decompose as $f = g + P|_I$ with $P\in\mathcal{P}_n(\mathbb{R})$ and $g$ belonging to the H\"older--Zygmund space of smoothness order $(n+1)p$?
\end{remark}

\begin{remark}[Connection with D\u{a}ianu's generalized stability theory]
It is instructive to compare our four-regime classification on an interval $I\subseteq\mathbb{R}$ with the generalized $\varphi$-stability and hyperstability theory for Fr\'echet's polynomial equations developed by D\u{a}ianu~\cite{Daianu_2014a, Daianu_2014b, Daianu_2019}. Working globally for mappings $f:A\to B$ from a commutative monoid or $n!$-divisible abelian group $A$ into a Banach space $B$ under a general control inequality $\|\Delta_y^{n+1} f(x)\|\le\varphi(x,y)$, D\u{a}ianu uses recursive direct methods~\cite{Daianu_2014a, Daianu_2014b} and an iterative fixed-point approach~\cite{Daianu_2019} to construct an approximating polynomial map $P = \sum_{i=0}^n m_i\in\mathcal{P}_n(A,B)$ whose $i$-th monomial component is extracted by dyadic rescaling ($y\mapsto 2^k y$ or $y\mapsto 2^{-k} y$). His stability criteria are governed by the convergence of the upward and downward dyadic series $\sum_{k=0}^\infty 2^{-i(k+1)}\varphi_0(2^k y)$ and $\sum_{k=0}^\infty 2^{ik}\varphi_0(2^{-k-1} y)$ for $i=1,\dots,n$, where $\varphi_0(y):=\max_{0\le j\le n-1}\varphi(jy,y)$, yielding three global stability cases (purely upward, purely downward, and mixed) together with hyperstability criteria~\cite{Daianu_2019}.

Specializing D\u{a}ianu's framework to $A=B=\mathbb{R}$ and the power-type control function $\varphi(x,y)=\varepsilon |y|^{(n+1)p}$ (with $s=(n+1)p$) highlights both the overlap and the complementarity with the present note:
\begin{itemize}
\item \emph{Global weighted stability in the intermediate regime $0<p<1$.} Because the $k$-th terms of the upward and downward dyadic series scale like $2^{(s-i)k}$ and $2^{(i-s)k}$, respectively, D\u{a}ianu's criteria apply whenever $s=(n+1)p\notin\{1,\dots,n\}$: upward convergence holds for all $i=1,\dots,n$ when $0<p<\frac{1}{n+1}$, mixed (splitting) convergence holds when $\frac{k}{n+1}<p<\frac{k+1}{n+1}$ ($1\le k\le n-1$), and downward convergence holds for all $i=1,\dots,n$ when $\frac{n}{n+1}<p<1$. Thus, although Proposition~5.1 shows that \emph{uniform} bounded-distance stability and $C^n$-Lipschitz regularity fail for every $p\in(0,1)$, global \emph{weighted} stability of the form $|f(y)-P(y)|\le C\varepsilon |y|^{(n+1)p}$ ($y\in\mathbb{R}$) still holds away from the singular exponents $p\in\{\frac{1}{n+1},\dots,\frac{n}{n+1}\}$ (consistent with the example $f(x)=x_+^{(n+1)p}$, which satisfies this weighted bound with $P\equiv 0$).
\item \emph{Local setting, exact equivalence, and sharp constants for $p\ge 1$.} D\u{a}ianu's global algebraic method relies on unrestricted dyadic scaling on $A$ and therefore does not apply directly on a bounded or arbitrary real interval $I\subseteq\mathbb{R}$, nor does it yield regularity of the remainder $f-P|_I$. In the real-variable setting, our results complement his framework by establishing local superstability on any nondegenerate interval $I$ for $p>1$ (Theorem~\ref{thm:super}) and, at the critical threshold $p=1$ (where $s=n+1>n$ falls in the downward regime globally), proving the exact equivalence of the unmixed and mixed inequalities with the same constant $\varepsilon$, characterizing $f-P|_I$ as $C^n$ with $\varepsilon$-Lipschitz $n$-th derivative (Theorem~\ref{thm:crit}), and obtaining the sharp Chebyshev and Taylor approximation constants on any open interval $I$ (Corollary~3.2).
\end{itemize}
\end{remark}


\begin{thebibliography}{99}

\bibitem{Albert_Baker_1983}
M. Albert and J. A. Baker, Functions with bounded $n$-th differences,
\textit{Ann. Polon. Math.} \textbf{43} (1983), 93--103.

\bibitem{AlmiraHu_2027}
J. M. Almira and Y. Q. Hu, \emph{Polynomials. A Functional Equations Approach},
Birkh\"auser Advanced Texts, 2027.

\bibitem{Daianu_2014a}
D. M. D\u{a}ianu, Recursive procedure in the stability of Fr\'echet polynomials,
\textit{Adv. Difference Equ.} \textbf{2014} (2014), Art.~16.

\bibitem{Daianu_2014b}
D. M. D\u{a}ianu, A stability criterion for Fr\'echet's first polynomial equation,
\textit{Aequationes Math.} \textbf{88}(3) (2014), 233--241.

\bibitem{Daianu_2019}
D. M. D\u{a}ianu, Fixed point approach to the stability of generalized polynomials,
\textit{Fixed Point Theory} \textbf{20}(1) (2019), 135--156.

\bibitem{Ger}
R. Ger, On extensions of polynomial functions,
\textit{Results Math.} \textbf{26}(3--4) (1994), 281--289.

\bibitem{GKS_2002}
J. Gilewicz, Yu. V. Kryakin, and I. A. Shevchuk, Boundedness by $3$ of the Whitney interpolation constant,
\textit{J. Approx. Theory} \textbf{119} (2002), 271--290.

\bibitem{Hopf_1926}
E. Hopf, \emph{\"Uber die Zusammenh\"ange zwischen gewissen h\"oheren Differenzenquotienten reeller Funktionen einer reellen Variablen und deren Differenzierbarkeitseigenschaften},
Inaugural-Dissertation, Friedrich-Wilhelms-Universit\"at zu Berlin, Norddeutsche Buchdruckerei und Verlagsanstalt, Berlin, 1926.

\bibitem{Hyers_1941}
D. H. Hyers, On the stability of the linear functional equation,
\textit{Proc. Nat. Acad. Sci. U.S.A.} \textbf{27} (1941), 222--224.

\bibitem{Kuczma_2009}
M. Kuczma, \emph{An Introduction to the Theory of Functional Equations and Inequalities},
2nd ed., Birkh\"auser, Basel, 2009.

\bibitem{Maksa_Pales_2009}
G. Maksa and Z. P\'ales, Decomposition of higher-order Wright-convex functions,
\textit{J. Math. Anal. Appl.} \textbf{359} (2009), 439--443.

\bibitem{Ng_1987}
C. T. Ng, Functions generating Schur-convex sums,
in \emph{General Inequalities 5} (Oberwolfach, 1986), Internat. Schriftenreihe Numer. Math., Vol.~80, Birkh\"auser, Basel, 1987, pp.~433--438.

\bibitem{Pales_Shihab_2022}
Z. P\'ales and M. K. Shihab, Decomposition of higher-order Wright convex functions revisited,
\textit{Results Math.} \textbf{77} (2022), Art.~73.

\bibitem{Popoviciu_1934}
T. Popoviciu, Sur quelques propri\'et\'es des fonctions d'une ou de deux variables r\'eelles,
\textit{Mathematica (Cluj)} \textbf{8} (1934), 1--85.

\bibitem{Popoviciu_1944}
T. Popoviciu, \emph{Les fonctions convexes},
Actualit\'es Scientifiques et Industrielles, fasc.~992, Hermann \& Cie, Paris, 1944.

\bibitem{Rassias_1978}
Th. M. Rassias, On the stability of the linear mapping in Banach spaces,
\textit{Proc. Amer. Math. Soc.} \textbf{72} (1978), 297--300.

\bibitem{Whitney_1957}
H. Whitney, On functions with bounded $n$-th differences,
\textit{J. Math. Pures Appl.} (9) \textbf{36} (1957), 67--95.

\end{thebibliography}
\end{document}